\documentclass{birkjour}

\usepackage{amsmath, amssymb}
\usepackage{amsfonts}
\usepackage{graphicx}
\usepackage{mathrsfs}
\usepackage[arrow,matrix,curve,cmtip,ps]{xy}
\usepackage{amsthm}
\usepackage{enumerate}
\usepackage{color}
\usepackage[colorlinks]{hyperref}
\usepackage{tikz}

 \newtheorem{thm}{Theorem}[section]
 \newtheorem{cor}[thm]{Corollary}
 \newtheorem{lem}[thm]{Lemma}
 \newtheorem{prop}[thm]{Proposition}
 \theoremstyle{definition}
 \newtheorem{defn}[thm]{Definition}
 \theoremstyle{remark}
 \newtheorem{rem}[thm]{Remark}
 \newtheorem{example}[thm]{Example}

\newcommand{\Ann}{\mathrm{Ann}}
\newcommand{\T}{\mathbb{T}}
\newcommand{\upe}{U^\perp}
\newcommand{\hup}{H_U^{\perp}}
\newcommand{\ch}{\mathfrak{C}(H)}
\newcommand{\chp}{\mathfrak{C}(H^\perp_U)}
\newcommand{\cl}{{\mathrm{\bf cl}}}
\newcommand{\inte}{{\mathrm{\bf int}}}
\newcommand{\op}{{\mathrm{\bf Op}}(\mathbb{T})}
\newcommand{\jhu}{J_{(H,U)}}
\newcommand{\shu}{\Sigma(H,U)}

\newcommand{\supp}{\mathrm{\bf supp ~}}

\begin{document}

%
%
%
%
%
%
%
%
%

\title[Annihilators and regular ideals]{Annihilators and regular ideals in the graph $C^*$-algebras}


\author[H. Larki]{Hossein Larki}
\address{Department of Mathematics\\
Faculty of Mathematical Sciences and Computer\\
Shahid Chamran University of Ahvaz\\
P.O. Box: 83151-61357\\
Ahvaz\\
 Iran}

\email{h.larki@scu.ac.ir}



\date{\today}


\begin{abstract}
We characterize the (two-sided) annihilators and regular ideals of the graph $C^*$-algebra $C^*(E)$ associated with a row-finite graph $E$ with no sources. While previous studies in this area have primarily focused on gauge-invariant ideals, we provide a complete description of annihilators for arbitrary ideals by means of their associated ideal pairs. We also prove that every non-gauge-invariant primitive ideal of $C^*(E)$ has zero annihilator and, consequently, every regular primitive ideal of $C^*(E)$ is gauge-invariant. Furthermore, we show that the following conditions are equivalent: $E$ satisfies Condition (L); the annihilator of every ideal of $C^*(E)$ is gauge-invariant; and every regular ideal of $C^*(E)$ is gauge-invariant.
\end{abstract}

\maketitle

\section{Introduction}

Let $A$ be a $C^*$-algebra. Given a subset $X\subseteq A$, the (two-sided) \emph{annihilator} of $X$ is
$$\Ann_A (X):=\{a\in A: ax=xa=0 \text{ for all }x\in X \}.$$
The $\Ann_A(X)$ is norm-closed and is, moreover, a two-sided ideal of $A$ whenever $X$ is a two-sided ideal (cf. \cite[Proposition 2.2]{exe23}). Throughout, we will usually drop the subscript and simply write $\Ann(X)$ when the ambient $C^*$-algebra is clear from the context. By an \emph{ideal} we always mean a closed two-sided one. An ideal $I$ of $A$ is said to be \emph{regular} if $\Ann(\Ann(I))=I$.

In \cite{bro22}, the annihilator and regularity properties of gauge-invariant ideals in the graph $C^*$-algebras $C^*(E)$ were investigated. To be more precise, the following results were established for a given gauge-invariant ideal $J_H$ of $C^*(E)$ that
\begin{enumerate}
  \item $\Ann(J_H)=J_{H^\perp}$, where $H^\perp:=E^0\setminus \overline{H}$,
  \item $J_H$ is a regular ideal if and only if $H^{\perp \perp}=H$, and also
  \item if $E$ satisfies Condition (L) and $J_H$ is a regular ideal, then the quotient graph $E\setminus H$ satisfies Conditions (L) as well.
\end{enumerate}
These results were also extended in \cite{vas23, sch22} in the setting of countable graphs and row-finite $k$-graphs. The aim of this paper is to provide a complete description of annihilators and regular ideals in graph $C^*$-algebras. Our key tool to do this is \cite[Theorem 5.1]{car16} which asserts that every ideal of $C^*(E)$ gives rise to an ideal pair $(H,U)$ for $E$ and the map $(H,U)\mapsto \jhu$ is a bijection between ideal pairs for $E$ and (closed two-sided) ideals of $C^*(E)$ (see Subsection \ref{ss2.2} for a brief review). Observe that any gauge-invariant ideal $J_H$ is corresponding with the ideal pair $(H,U_\emptyset)$, so we have $J_H= J_{(H,U_\emptyset)}$.

The paper is organized as follows. In Section 2, we review the necessary background on graph $C^*$-algebras and their ideal structure from \cite{rae05, car16}. In Section 3, we compute the annihilator of an arbitrary ideal $\jhu$ by introducing an associated ideal pair $(H,U)^\perp$ such that $\Ann(\jhu)=J_{(H,U)^\perp}$ (Theorem \ref{thm3.5}). In Section 4, we establish equivalent characterizations of Condition (L) for $E$ in terms of annihilators and regular ideals. Note that Condition (L) for $E$ gives rise the \emph{ideal intersection property} for the inclusion $C^*(E)^\gamma \subseteq C^*(E)$, where $C^*(E)^\gamma$ is the fixed point subalgebra for the gauge action $\gamma:\T \curvearrowright C^*(E)$. So, statement (3) above implies that if $E$ satisfies Condition (L), then
\begin{equation}
J \mapsto J\cap C^*(E)^\gamma
\end{equation}
is an isomorphism from the Boolean algebra of regular ideals in $C^*(E)$ onto that in the subalgebra $C^*(E)^\gamma$.\footnote{Note that this result is studied in \cite{bro24,exe23} for more general inclusions $A\subseteq B$ of $C^*$-algebras.} Proposition \ref{prop4.1} in Section 4 asserts that the reverse of this result holds as well. Moreover, we obtain as an immediate consequence of Proposition \ref{prop4.1} that: the inclusion $C^*(E)^\gamma \subseteq C^*(E)$ satisfies the ideal intersection property if and only if its quotients by regular ideals satisfy this property.

In Section 5, we characterize regular ideals by deriving necessary and sufficient conditions on their associated ideal pairs. Finally, in Section 6, we  show that every non-gauge-invariant primitive ideal of $C^*(E)$ has zero annihilator and deduce that every regular primitive ideal is gauge-invariant.

\begin{rem}
Although the results of this paper are established for the graph $C^*$-algebras associated to row-finite graphs without sources, we expect that several of them can be generalized to arbitrary graph $C^*$-algebra by employing the desingularizing method of \cite{dri05}.
\end{rem}


\section{Preliminaries}

We give here a brief overview of necessary facts about the graph $C^*$-algebras and their ideal structure.

\subsection{Graph $C^*$-algebras}\label{ss2.1}

In this paper, we deal only with the $C^*$-algebras of row-finite graphs with no sources, so we may follow definitions and notations of the Raeburn's monograph \cite{rae05} for the reader's convenience.

A (\emph{directed}) \emph{graph} is a quadruple $E=(E^0,E^1,r,s)$ consisting of countable sets $E^0$ and $E^1$, as the vertex and edge sets, respectively, and the range and source maps $r,s:E^1\rightarrow E^0$. We say that $E$ is a \emph{row-finite graph without sources} whenever $0<|r^{-1}(v)|<\infty$ for all $v\in E^0$.

{\bf Standing Assumption.} All graphs throughout the paper will be assumed to be row-finite without sources.

A \emph{path} in $E$ is a sequence $\alpha=e_1\ldots e_n\in (E^1)^n$ satisfying $s(e_i)=r(e_{i+1})$ for $1\leq i\leq n-1$. Then, $|\alpha|:=n$ is the \emph{length} of $\alpha$.  A \emph{closed path} is a path $\alpha=e_1\ldots e_n$ with $n\geq 1$ satisfying $s(e_n)=r(e_1)$; if, in addition, the vertices $r(e_i)$ are pairwise distinct, then $\alpha$ is called a \emph{cycle}. A \emph{cyclic permutation} of a closed path $\alpha=e_1\ldots e_n$ is a path of the form $\beta=e_i\ldots e_n e_1\ldots e_{i-1}$ for some $1\leq i \leq n$; hence we have $\alpha \gamma=\gamma \beta$ for $\gamma:=e_1\ldots e_{i-1}$. A path $\beta=f_1\ldots f_m$ is called an \emph{entrance} for $\alpha$ if $r(f_1)=r(e_i)$ and $f_1\neq e_i$ for some $1\leq i\leq n$ (in this case, we say that $\alpha$ has an entrance from $s(\beta)$). Thus, a closed path $\alpha=e_1 \ldots e_n$ is a cycle with no entrances if and only if its vertices $\{r(e_i): 1\leq i\leq n\}$ are pairwise distinct and $r^{-1}(r(e_i))=\{e_i\}$ for all $1\leq i\leq n$.

\begin{defn}
A graph $E$ is said to satisfy \emph{Condition (L)} whenever every closed path (or equivalently, every cycle) in $E$ has an entrance.
\end{defn}

The \emph{finite path space of $E$} is
$$E^*=E^0 \cup \{\alpha=e_1\ldots e_n: n\geq 1 \text{ and } s(e_i)=r(e_{i+1}) \text{ for } 1\leq i\leq n-1\}, $$
in which every vertex $v\in E^0$ is regarded as a path with the length zero. One may simply extend the maps $r,s$ on all elements $\alpha\in E^*$ by defining $r(\alpha):=r(e_1)$ and $s(\alpha):=s(e_n)$ whenever $\alpha=e_1\ldots e_n$ with $n\geq 1$, and $r(\alpha)=s(\alpha):=v$ whenever $\alpha=v\in E^0$. For $X\subseteq E^0$, we use the notations $XE^*:=\{\alpha\in E^*: s(\alpha)\in X\}$ and $E^* X:=\{\alpha\in E^*: r(\alpha)\in X\}$; in the case that $X=\{v\}$ is a singleton set, we simply write $vE^*$ and $E^*v$ instead of $\{v\}E^*$ and $E^*\{v\}$ respectively.

\begin{defn}
Let $E$ be a (row-finite) graph (without sources). A \emph{Cuntz-Krieger $E$-family} is a collection $\{s_e,p_v:v\in E^0,e\in E^1\}$ of mutually orthogonal projections $\{p_v:v\in E^0\}$ and partial isometries $\{s_e:e\in E^1\}$ in a $C^*$-algebra satisfying the following relations:
\begin{enumerate}
  \item $s_e^*s_e=p_{s(e)}$ for all $e\in E^1$,
  \item $s_e s^*_e\leq p_{r(e)}$ for all $e\in E^1$, and
  \item $p_v=\sum_{r(e)=v}s_es_e^*$ for all $v\in E^0$.
\end{enumerate}
The \emph{graph $C^*$-algebra} $C^*(E)$ is the universal $C^*$-algebra generated by a Cuntz-Krieger $E$-family $\{s_e,p_v\}$.
\end{defn}

For any nonempty graph $E$, one may easily find a Cuntz-Krieger $E$-family $\{S_e,P_v\}$ with every $P_v$ and every $S_e$ nonzero (see the paragraph after \cite[Example 1.9]{rae05}), and hence the generators $\{s_e,p_v\}$ of $C^*(E)$ are all nonzero by the universality. Moreover, we have
$$C^*(E)=\overline{\mathrm{span}}=\{s_\alpha s_\beta^*: \alpha,\beta\in E^* \text{ with } s(\alpha)=s(\beta)\},$$
where $s_\alpha:=s_{e_1} \ldots s_{e_n}$ for $\alpha=e_1\ldots e_n\in E^*\setminus E^0$, and $s_\alpha:=p_v$ for $\alpha=v\in E^0$.

\subsection{The ideal structure of $C^*(E)$}\label{ss2.2}
One of our key tools in this paper is the Carlsen-Sims' description of ideals in a graph $C^*$-algebra $C^*(E)$ \cite{car16} which we briefly recall in this subsection.

Let $E$ be a graph. For $v,w\in E^0$, by $v\leq w$ we mean there is a path $\alpha\in E^*$ with $r(\alpha)=v$ and $s(\alpha)=w$; otherwise, we write $v\nleq w$. If $X\subseteq E^0$, we write $v \leq X$ whenever $v\leq w$ for some $w\in X$. A subset $H\subseteq E^0$ is called \emph{hereditary} if $v\in H$ and $v\leq w$ imply $w\in H$, and \emph{saturated} if $v\in E^0$ and $s(r^{-1}(v))\subseteq H$ imply $v\in H$. Given a saturated hereditary set $H$, the \emph{quotient graph} of $E$ by $H$ is the subgraph
$$E\setminus H:=(E^0\setminus H, s^{-1}(E^0\setminus H), r,s),$$
where $r,s$ is the restriction of those on $(E\setminus H)^1=s^{-1}(E^0\setminus H)$. We denote by $\ch$ the set of all cycles with no entrances in $E\setminus H$. Note that, since $E\setminus H$ is a subgraph of $E$, an element $\mu\in \ch$ may have an entrance as a cycle in $E$. In this case, all entrances for $\mu$ necessarily come from $H$.

For a subset $X\subseteq E^0$, we let $J_X$, or $\langle \{p_v: v\in X\}\rangle_{C^*(E)}$ alternatively, be the ideal of $C^*(E)$ generated by $\{p_v:v\in X\}$. It is known that if $J$ is an ideal of $C^*(E)$ then $H_J:=\{v\in E^0:p_v\in J\}$ is hereditary and saturated. Moreover, if $H$ is a hereditary subset of $E^0$, then the ideal $J_H$ is equal to
\begin{equation}\label{eq2.1}
J_H=\overline{\mathrm{span}}\{s_\alpha p_v s_\beta^*: v\in H \text{ and } \alpha,\beta \in E^*v\}.
\end{equation}
(see the paragraph following \cite[Lemma 3.2]{bat02}, for example.)

We now recall from \cite{car16} the definition of ideal pairs and associated ideals in $C^*(E)$. As usual, we regard the unit circle $\mathbb{T}$ as a topological space, and also the continuous $\mathbb{C}$-valued function space $C(\T)$ as a $C^*$-algebra with the natural operations. For every $X\subseteq \mathbb{T}$, let us denote by $\inte(X)$ and $\cl(X)$ the interior and closure of $X$ in $\mathbb{T}$, respectively. Moreover, we write $\op$ for the collection of proper open subsets of $\mathbb{T}$. In the sequel, we shall frequently use the following functions in $C(\T)$.

\begin{defn}\label{defn2.3}
For every $U\in \op$, we define the function
$$h_U(t):=\inf \{|t-z|: z\in \T\setminus U\}$$
in $C(\T)$ with the support $\{t\in \T:h_U(t)\neq 0\}=U$.
\end{defn}

Note that an elementary argument shows that the ideal generated by $h_U(t)$  in $C(\T)$, denoted by $\langle h_U \rangle_{C(\T)}$, is equal to
$$\{f\in C(\T): f=0 \text{ on } \T\setminus U\}.$$
Now, the definition of an ideal pair for $E$.

\begin{defn}[\cite{car16}]
Let $E$ be a graph. An \emph{ideal pair} for $E$ is a pair $(H,U)$ consisting a saturated hereditary set $H$ and a function $U:\ch \rightarrow \op$ such that $U(\mu)=U(\nu)$ whenever cycles $\mu, \nu$ are permutations of each other. The set of cycles in $\ch$ with nonempty range under $U$ is denoted by $\supp U$, i.e.,
$$\supp U:=\{\mu\in \ch: U(\mu)\neq \emptyset\}.$$
In the case that $U(\mu)=\emptyset$ for all $\mu\in \ch$ (i.e. $\supp U=\emptyset$), we will write $U=U_\emptyset$.
\end{defn}

Let $(H,U)$ be an ideal pair for $E$. The ideal $\jhu$ of $C^*(E)$, associated to $(H,U)$, is generated by projections $p_v$ with $v\in H$ and moreover elements $\tau_\mu^U$ with $\mu\in \ch$. So, let us here review the definition of elements $\tau_\mu^U$ in $C^*(E)$ from \cite{car16}. The definition is divided into two cases: cycles $\mu\in \ch$ with an entrance in $E$ and those without an entrance in $E$. If $\mu$ has no entrances in $E$, we then have $s_\mu s_\mu^*=s_\mu^* s_\mu=p_{r(\mu)}$ and $s_\mu$ is a unitary in the corner $p_{r(\mu)} C^*(E) p_{r(\mu)}=C^*(s_\mu)$. By this, there exists an isomorphism
\begin{equation}\label{eq2.2}
\pi: p_{r(\mu)} C^*(E) p_{r(\mu)} \longrightarrow C(\T)
\end{equation}
mapping $p_{r(\mu)}$ and $s_\mu$ to the unit function $\mathbf{1}_{\T}$ and the monomial $f(t)=t$, respectively. In this case, we define $\tau_\mu^U:=\pi^{-1}(h_{U(\mu)})$, where $h_{U(\mu)}$ is the function defined in Definition \ref{defn2.3}.

In the case that $\mu$ has an entrance in $E$, we have $s_\mu s_\mu^* <s_\mu^* s_\mu$ and the $C^*$-subalgebra $C^*(s_\mu)$ is isomorphic to the Toeplitz algebra $\mathcal{T}$. Let $\psi: \mathcal{T} \rightarrow C^*(s_\mu)$ be the isomorphism carrying the unilateral shift operator to $s_\mu$. Moreover, one may follow \cite[Section 5]{car16} to define a certain $*$-homomorphism $\varphi: C(\T) \rightarrow \mathcal{T}$. Now we put $\tau_\mu^U:=(\psi \circ \varphi)(h_{U(\mu)})$ in this case. Consequently, for every $\mu\in \ch$, we have defined
$$\tau_\mu^U:=\left\{
  \begin{array}{ll}
    \pi^{-1} (h_{U(\mu)}) & \text{if } \mu \text{ has no entrance in $E$} \\
    \psi(\varphi(h_{U(\mu)})) & \text{otherwise},
  \end{array}
\right.
$$
which belongs to the subalgebra $C^*(s_\mu)\subseteq p_{r(\mu)} C^*(E) p_{r(\mu)}$ in both cases.

\begin{defn}
Given any ideal pair $(H,U)$ for $E$, we define the ideal $\jhu$ of $C^*(E)$ by the ideal generated by $\{p_v:v\in H\}\cup \{\tau_\mu^U:\mu\in \ch\}$.
\end{defn}

The following is proved in Theorem 5.1 and Lemma 5.2 of \cite{car16}:

\begin{prop}\label{prop2.6}
Let $E$ be a graph. Then $(H,U)\mapsto \jhu$ establish a bijection between the set of ideal pairs for $E$ and the set of ideals of $C^*(E)$. In particular, we have $H_{\jhu}=H$ for every ideal pair $(H,U)$.
\end{prop}

At the end of this section, we notice that $\tau_\mu^U=0$ whenever $U(\mu)=\emptyset$. So, in case $U=U_\emptyset$, then $\jhu$ is equal to $J_H$ the ideal of $C^*(E)$ generated by $\{p_v:v\in H\}$.


\section{Annihilators}

In this section, we compute the annihilator of an ideal $\jhu$ in a graph $C^*$-algebra $C^*(E)$. For this, since $\Ann(\jhu)$ is an ideal of $C^*(E)$ \cite[Proposition 2.2]{exe23}, it suffices to introduce an ideal pair $(H,U)^\perp$ such that $\Ann(\jhu)=J_{(H,U)^\perp}$. This result will have several consequences; in particular, we may completely characterize regular ideals of $C^*(E)$ by giving equivalent conditions on the underlying ideal pairs (Theorem \ref{thm4.1}) and moreover, regular primitive ideals of $C^*(E)$ are all gauge-invariant (Corollary \ref{cor5.4}).

For a path $\mu=e_1\ldots e_n$ in $E$, we use the notation $\mu^0:=\{r(e_i): 1\leq i\leq n\} \cup \{s(e_n)\}$ for the set of vertices on $\mu$. Moreover, if $X$ is a subset of $E^0$, then we define
$\overline{X}:=\{r(\mu): \mu\in E^*, ~ s(\mu)\in X\} \subseteq E^0$. Clearly, $X\subseteq \overline{X}$.

\begin{defn}\label{defn3.1}
Let $(H,U)$ be an ideal pair for $E$. Put
\begin{equation}\label{eq3.1}
\Sigma(H,U):=H \cup \left(\bigcup\left\{\mu^0: \mu \in \supp U\right\}\right).
\end{equation}
Note that every entrance for $\mu\in \ch$ in $E$ comes from $H$ so, $\Sigma(H,U)$ is a hereditary subset of $E^0$. Then, we define $(H,U)^{\perp}:=(H^\perp_U, U^\perp)$ by $H_U^\perp:=E^0\setminus \overline{\shu }$ and the function $\upe:\chp \longrightarrow \op$ by
$$\upe(\mu):=\left\{
          \begin{array}{ll}
            \mathbb{T}\setminus \cl(U(\mu)) & \mu\in \chp \cap \ch \\
            \emptyset & \mu\in \chp \setminus \ch.
          \end{array}
        \right.
$$
\end{defn}

For example, in the following graph, if $H=\{v\}$ and $U:\ch\rightarrow \op$ is defied by $U(\mu)=\{\exp(it):0<t<\pi\}$, then  $\Sigma(H,U)=\{v,u\}$ and $\overline{\Sigma(H,U)}=\{v,u,x\}$. Therefore, $H_U^\perp=\{w\}$, $\chp=\emptyset$ and $(H,U)^\perp=(\{w\},U_\emptyset)$.

\begin{center}
\begin{tikzpicture}[thick]
\node (v) at (1.5,0) {$v$};
\node (u) at (0,.5) {$u$};
\node (w) at (-2,-.5) {$w$};
\node (x) at (0,-.5) {$x$};

\draw[->] (u) ..controls (-1,-.2) and (-1,1.2) .. node[left=0pt] {$\mu$} (u);
\draw[->] (x) ..controls (-.7,-1.4) and (.7,-1.4) .. node[left=10pt] {$\nu$} (x);

\path[<-] (u) edge node[above=-14pt] {} (v);
\path[<-] (x) edge node[above=-14pt] {} (v);
\path[<-] (x) edge node[above=-14pt] {} (w);

\draw[dashed,color=red] (1.5,0) ellipse (5mm and 5mm) node[right=15pt] {$H$};
\draw[dashed,color=red] (-2,-.5) ellipse (5mm and 5mm) node[left=15pt] {$H_U^\perp$};

\end{tikzpicture}
\end{center}

Here, there are some remarks which are clear by definition.

\begin{rem}\label{rem3.2}
Let $(H,U)$ be an ideal pair for $E$.

\begin{enumerate}
  \item In the case that $U=U_\emptyset$, we  have $\shu=H$, $\hup=E^0\setminus \overline{H}$ and $U^\perp= U_\emptyset$. That is, $(H,U_\emptyset)^\perp=(H^\perp,U_\emptyset)$.\footnote{The set $H^\perp:=E^0\setminus \overline{H}$ is considered in \cite{bro22,vas23}.}
  \item  For every $\mu\in \chp \cap \ch$, one may check that $U^\perp(\mu)$ is a proper (open) subset of $\T$. Indeed, the case $U^\perp(\mu)=\T$ gives $U(\mu)=\emptyset$ and $\mu^0\subseteq \hup$, so $\mu\notin \chp$ a contradiction.
    \item For every $\mu\in \chp\setminus \ch$, we have $\mu^0\subseteq H$. Indeed, if $\mu^0\subseteq E^0\setminus H$ on the contrary, then there are no entrances for $\mu$ from $\Sigma(H,U)$. Thus $\mu^0\subseteq E^0\setminus \overline{\Sigma(H,U)}=\hup$ contradicting $\mu\in \chp$.
  \item Since $H\cap \hup=\emptyset$, every cycle in $\ch \cap\chp$ has no entrances in $E$. In particular, since $\supp U^\perp\subseteq \ch \cap \chp$,  $\supp U^\perp$ contains such cycles only. For instance, in case $E$ satisfies Condition (L) then $\supp U^\perp=\emptyset$ and $U^\perp=U_\emptyset$.
\end{enumerate}
\end{rem}

Furthermore, the following properties are immediate from Definition \ref{defn3.1} and stated here for reference in the proofs.

\begin{lem}
Let $(H,U)$ be an ideal pair for $E$. Then
\begin{enumerate}
  \item $H\cap \hup =\emptyset$ and $H \cap \overline{\Sigma (\hup, U^\perp)} =\emptyset$.
  \item $\supp U^\perp=\{\mu\in \supp U: \cl(U(\mu))\neq \T\}\subseteq \supp U$.
  \item $\Sigma(H,U) \cap \Sigma(\hup,U^\perp)=\bigcup \{\mu^0:\mu\in \supp U^\perp\}$.
  \item $H\subseteq (\hup)_{U^\perp}^\perp$.
\end{enumerate}
\end{lem}

We shall need the following two lemmas to prove Theorem \ref{thm3.5}. In particular, they show that the pair $(H,U)^\perp$ of Definition \ref{defn3.1} is an ideal pair for $E$.

\begin{lem}\label{lem3.4}
Let $(H,U)$ be an ideal pair and $J_{(H,U)}$ the associated ideal in $C^*(E)$. Then
$$H_{\mathrm{Ann}(\jhu)}=\hup.$$
In particular, $\hup$ is a saturated hereditary subset of $E^0$.
\end{lem}

\begin{proof}
First, we show that $\hup \subseteq H_{\mathrm{Ann}(\jhu)}$. For this, let $X:=\Sigma(H,U)$ as in (\ref{eq3.1}) above and $J_X$ the ideal of $C^*(E)$ generated by $\{p_v:v\in X\}$. Then $X$ is a hereditary subset of $E^0$ and we have
\begin{equation}\label{eq3.2}
J_X=\overline{\mathrm{span}}\{s_\alpha p_v s_\beta^*: v\in X \text{ and } \alpha,\beta\in E^*v\}.
\end{equation}
Moreover, $\jhu\subseteq J_X$ because $H\subseteq X$ and for any nonzero generator $\tau_\mu^U$ of $\jhu$, we have $r(\mu)\in X$ and $\tau_\mu^U\in C^*(s_\mu) \subseteq p_{r(\mu)} C^*(E) p_{r(\mu)}\subseteq J_X$. Fix some $w\in \hup$ and assume a term $a=s_\alpha p_v s_\beta^*\in J_X$ of (\ref{eq3.2}) is given. Then $r(\alpha),r(\beta)\in \overline{X}=E^0\setminus \hup$, and the Cuntz-Krieger relations imply $p_v a=a p_v=0$. Since the span of such elements $a$ is dense in $J_X \supseteq J_{(H,U)}$, it follows $p_v\in \mathrm{Ann}(\jhu)$. Thus $v\in H_{\mathrm{Ann}(\jhu)}$ and we deduce that $\hup \subseteq H_{\mathrm{Ann}(\jhu)}$.

To prove the reverse inclusion, we prove the contrapositive statement. So, fix some $v\in E^0\setminus \hup=\overline{X}$. Then, one may pick a path $\alpha\in E^*$ such that $r(\alpha)=v$ and $s(\alpha)\in X=\Sigma(H,U)$. In the case that $s(\alpha) \in H$, then
$$0\neq p_v s_\alpha= s_\alpha \in \jhu,$$
giving $p_v\notin \mathrm{Ann}(\jhu)$ or equivalently, $v \notin H_{\mathrm{Ann}(\jhu)}$. In the other case, $s(\alpha)\in \mu^0$ for some $\mu\in \supp U$. Without loss of generality, we can enlarge $\alpha$, denote it again by $\alpha$, so that $s(\alpha)=r(\mu)$. Then
$$s_\alpha^* p_v s_\alpha \tau_\mu^U = p_{s(\alpha)} \tau_\mu^U= p_{r(\mu)} \tau_\mu^U = \tau_\mu^U \in \jhu \setminus \{0\},$$
concluding again $p_v\notin \mathrm{Ann}(\jhu)$ and $v \notin H_{\mathrm{Ann}(\jhu)}$ in this case. Since $v\in E^0\setminus \hup$ was arbitrary, it follows $H_{\mathrm{Ann}(J_{(H,U)})} \subseteq \hup$ as desired.

The last statement follows from the first one and \cite[Lemma 3.2]{bat02}.
\end{proof}

\begin{lem}\label{lem3.5}
For any ideal pair $(H,U)$ for $E$, the pair $(H,U)^\perp$ defined in Definition \ref{defn3.1}, is an ideal pair as well.
\end{lem}

\begin{proof}
By Lemma \ref{lem3.4}, $\hup$ is a saturated hereditary subset of $E^0$. Moreover, in light of Remark \ref{rem3.2}(2), $U^\perp(\mu)$ is a proper open subset of $\mathbb{T}$ for every $\mu\in\chp$. So, it remains to check that $U^\perp(\mu)=U^\perp(\nu)$ for every $\mu,\nu\in \chp$ which are permutations of each other. However, according to the definition of $U^\perp$ in Definition \ref{defn3.1}, this property follows immediately from that for $U$.
\end{proof}

We now are in a position to prove the key result of the paper.

\begin{thm}\label{thm3.5}
For any ideal $\jhu$ of $C^*(E)$, we have
$$\mathrm{Ann}(\jhu)=J_{(H,U)^\perp}.$$
\end{thm}

\begin{proof}
By Lemma \ref{lem3.5}, the pair $(H,U)^\perp=(\hup,U^\perp)$ is an ideal pair for $E$. For convenience, let $I:=\mathrm{Ann}(\jhu)$. We first prove that $J_{(\hup,U^\perp)}\subseteq I$, and then establish the reverse inclusion.

For $J_{(\hup,U^\perp)}\subseteq I$, we verify that the generators of $J_{(\hup,U^\perp)}$ belong to $I$. Since $H_I=\hup$ by Lemma \ref{lem3.4}, we have $\{p_v: v\in\hup\} \subseteq I$. The other type of generators of $J_{(\hup,U^\perp)}$ is of the form of $\tau_\mu^{U^\perp}=\pi^{-1} (h_{U^\perp(\mu)}(t))$, where $\pi$ is the isomorphism of (\ref{eq2.2}) and $\mu\in \supp U^\perp$. Recall that cycles in $\supp \upe$ have no entrances in $E$ (Remark \ref{rem3.2}(4)). So, fix an arbitrary $\mu\in \supp U^\perp$. Put
\begin{equation}\label{eq3.3}
X:=H \cup \left( \bigcup \left\{\nu^0: \nu\in \supp U \text{ and } \nu^0\cap\mu^0=\emptyset  \right\} \right),
\end{equation}
that is $X=\Sigma(H,U)\setminus \mu^0$, and let $J_X$ be the ideal generated by $\{p_v:v\in X\}$ in $C^*(E)$. Then, $X$ is a hereditary subset of $E^0$ and
$$J_X=\overline{\mathrm{span}}\{s_\alpha p_w s_\beta^*: w\in X, \alpha,\beta \in E^*w\}.$$
Since $\mu$ has no entrances in $E$ and $\mu^0\cap X=\emptyset$, for every element $s_\alpha p_w s_\beta^*$ in the above span, we have $r(\mu)\neq r(\alpha),r(\beta)$ and
$$p_{r(\mu)}(s_\alpha p_w s_\beta^*)=(s_\alpha p_w s_\beta^*)p_{r(\mu)}=0.$$
So, in light of $\tau_\mu^{U^\perp}\in p_{r(\mu)} C^*(E) p_{r(\mu)}$, we obtain $\tau^{U^\perp}_\mu\in \mathrm{Ann}(J_X)$.
By (\ref{eq3.3}), this says that $\tau_\mu^{U^\perp}$ annihilates the sub-ideal of $\jhu$ generated by all generators of $\jhu$ but $\{\tau_\nu^U:\nu\in \supp U \text{ with } \nu^0\cap \mu^0 \neq \emptyset\}$. In other words,
$$\tau_\mu^{U^\perp} \in \Ann \left(\left\langle p_v, \tau_\nu^U: v\in H \text{ and } \nu\in \supp U \text{ with } \nu^0\cap \mu^0=\emptyset \right\rangle_{C^*(E)}\right).$$

To complete this part of the proof, we show that $\tau_\mu^U$ annihilates also the remaining generators of $\jhu$, which are of the form of $\tau_\nu^U$ such that $\nu\in \supp U$ and $\nu^0\cap \mu^0\neq \emptyset$. So, pick some such $\nu\in \supp U$. Since $\mu$ is a cycle without an entrance, $\nu$ must be a permutation of $\mu$, that is $\nu\alpha=\alpha \mu$ for some $\alpha\in E^*$. Then the Cuntz-Krieger relations imply $s_\alpha^* s_\nu s_\alpha=s_\mu$ and $s_\alpha s_\mu s_\alpha^*=s_\nu$, and via the fact that $U(\mu)=U(\nu)$, they give
$$s_\alpha^* \tau_\nu^U s_\alpha=\tau_\mu^U \text{ and } s_\alpha \tau_\mu^U s_\alpha^*=\tau_\nu^U,$$
respectively. Therefore, without loss of generality, we may replace $\tau_\nu^U$ by $s_\alpha^* \tau_\nu^U s_\alpha=\tau_\mu^U$ and assume $\nu=\mu$. Now consider the isomorphism
\begin{equation*}
\pi:p_{r(\mu)} C^*(E) p_{r(\mu)} \longrightarrow C(\mathbb{T})
\end{equation*}
of (\ref{eq2.2}), which maps $\tau_\mu^U$ to $h_{U(\mu)}(t)$. Since $\{t\in \T:h_{U(\mu)}(t)=0\}=\T\setminus U(\mu))$ (cf. Definition \ref{defn2.3}), the ideal of $C(\mathbb{T})$ generated by $h_{U(\mu)}$ is equal to
$$\langle h_{U(\mu)}\rangle_{C(\mathbb{T})}=\{f\in C(\mathbb{T}): f=0 \text{ on } \T\setminus U(\mu)\}.$$
In particular, $U^\perp(\mu) \subseteq \T \setminus U(\mu)$ implies $h_{U^\perp(\mu)}\in \Ann_{C(\T)}(\langle h_{U(\mu)}\rangle_{C(\mathbb{T})})$. So, the isomorphism of (\ref{eq2.2}) in the reverse direction gives $\tau_\mu^{U^\perp}\in \mathrm{Ann}(J_{\tau_\mu^{U}})$, where $J_{\tau_\mu^U}$ is the ideal of $C^*(E)$ generated by $\tau_\mu^U$. Combining this observation with the preceding paragraph, we conclude that $\tau_\mu^{U^\perp}$ belongs to
$$\mathrm{Ann}\left( \left\langle \{p_v:v\in H\} \cup \{\tau_\nu^U: \nu \in \ch \} \right\rangle_{C^*(E)} \right)=\Ann(\jhu)=I,$$
and the proof of $J_{(\hup,U^\perp)}\subseteq I$ is completed.

In the second part, we prove the reverse containment. By Proposition \ref{prop2.6}, there is an ideal pair $(K,V)$ such that $I=J_{(K,V)}$. Also, Lemma \ref{lem3.4} implies that $K=\hup$. So, it suffices to show that each generator of $J_{(\hup,V)}$ of the form $\tau_\mu^V$ belongs to $J_{(\hup,U^\perp)}$.

Fix $\mu\in \supp V$ and consider the generator $\tau_\mu^{V}\in p_{r(\mu)} C^*(E) p_{r(\mu)}$ for $J_{(\hup,V)}$. Note that $\tau_\mu^V$ is nonzero and the fact
$$\tau_\mu^V\in J_{(\hup,V)}=\mathrm{Ann}(\jhu)$$
forces $\mu^0\subseteq E^0\setminus H$ (and hence $\mu^0\subseteq E^0 \setminus (H\cup \hup)$).\footnote{Given any ideal pairs $(H,U)$ and $(K,V)$, if a cycle $\mu\in \supp V$ satisfies $\mu^0\subseteq H$, then $p_{r(\mu)}\in \jhu$ and so $\tau_\mu^V=p_{r(\mu)}\tau_\mu^V\in \jhu$.} Then we have two cases for $\mu$:
 \begin{enumerate}
   \item $\mu$ has an entrance in the quotient graph $E\setminus H$, or
   \item $\mu\in \chp \cap \ch$.
 \end{enumerate}
In the case (1), $\mu\notin \ch$ and the fact $\mu^0 \subseteq E^0 \setminus \hup$ implies $\mu^0 \subseteq \overline{\shu}$
(see Definition \ref{defn3.1}). Hence, there is a path from the set $\shu \subseteq E^0\setminus \hup$ to $\mu$. This path is, of course, an entrance for $\mu$ in the quotient graph $E\setminus \hup$, contradicting $\mu\in\chp$. So, this case is not possible.

Now, assume the case (2) holds. Then $\mu$ is a cycle without an entrance in $E$ and we may again consider an isomorphism as in (\ref{eq2.2}), which carries elements $\tau_\mu^U$, $\tau_\mu^{U^\perp}$ and $\tau_\mu^V$ to the functions $h_{U(\mu)}$, $h_{U^\perp(\mu)}$ and $h_{V(\mu)}$ in $C(\mathbb{T})$, respectively. Moreover, the image of $p_{r(\mu)}\left(J_{\tau_\mu^U}\right) p_{r(\mu)}$ under this isomorphism is equal to the ideal
\begin{equation}\label{eq3.5}
\langle h_{U(\mu)} \rangle_{C(\T)}=\{f\in C(\mathbb{T}): f=0 \text{ on } \mathbb{T}\setminus U(\mu)\}
\end{equation}
in $C(\T)$. On the other hand, the isomorphism (\ref{eq2.2}) maps the element
$$\tau_\mu^V \in J_{(\hup,V)}=\mathrm{Ann}(\jhu) \subseteq \Ann(J_{\tau_\mu^U})$$
to $h_{V(\mu)}\in \Ann(\langle h_{U(\mu)} \rangle_{C(\T)})$, and via (\ref{eq3.5}) we must have $V(\mu)\subseteq \inte (\mathbb{T}\setminus U(\mu))=U^\perp(\mu)$.\footnote{In fact, $V(\mu)$ is an open subset of $\T\setminus U(\mu)$, so $V(\mu)\subseteq \inte(\T\setminus U(\mu))$.}
It follows $\tau_{\mu}^V\in J_{\tau_\mu^{U^\perp}} \subseteq J_{(\hup,U^\perp)}$, and we have shown that $J_{(\hup,U^\perp)}$ contains all generators of $I=J_{(\hup,V)}$. We are done.
\end{proof}

\begin{example}\label{ex3.7}
It is known that the Toeplitz $C^*$-algebra is isomorphic to the $C^*$-algebra of the following graph $E$:
\begin{center}
\begin{tikzpicture}
\node (v) at (0,0) {$v$};
\node (w) at (2,0) {$w$};

\draw[->] (v) .. controls (-1.5,1.2) and (-1.5,-1.2) .. node[left] {$\mu$} (v);
\path[<-] (v) edge node {} (w);
\end{tikzpicture}
\end{center}
In this graph,  $H=\{w\}$ is a saturated hereditary subset of $E^0$ and nontrivial ideal pairs for $E$ are of the form $(H,U_X)$, in which  $U_X:\ch \rightarrow \op$ is defined by $U_X(\mu)=X$ for some $X\in \op$.\footnote{The trivial ideal pairs are $(\emptyset,U_\emptyset)$ and $(E^0,U_\emptyset)$.} For such ideal pairs, we have $\overline{H}=E^0$ and $(H,U_X)^\perp=(\emptyset,U_\emptyset)$, so by Theorem \ref{thm3.5},
$$\Ann(J_{(H,U_X)})=J_{(\emptyset,U_\emptyset)}=(0).$$
In particular, the Toeplitz $C^*$-algebra has no nontrivial regular ideals.
\end{example}

\begin{example}\label{ex3.8}
Let $E$ be the graph:

\begin{center}
\begin{tikzpicture}
\node (a) at (0,0) {$\bullet$};
\node (b) at (2,0) {$\bullet$};
\node (v) at (0,-1.5) {$v$};
\node (w) at (2,-1.5) {$w$};

\draw[->] (a) .. controls (-1.5,1.2) and (-1.5,-1.2) .. node[left] {$\mu$} (a);
\path[->] (a) edge (b);
\path[->] (v) edge (a);
\path[->] (w) edge (b);

\end{tikzpicture}
\end{center}
Consider the saturated hereditary set $H=\{v\}$ with $\ch=\{\mu\}$. For every proper open subset $X$ of $\T$, we may define the ideal pair $(H,U_X)$, in which the map $U_X$ is defined by $U_X(\mu):=X$. Since $H_{U_X}^\perp=E^0\setminus \overline{H \cup \mu^0}=\{w\}$ and $\mathfrak{C}(H_{U_X}^\perp)=\emptyset$, Theorem \ref{thm3.5} yields
$$\Ann(J_{(H,U_X)})=J_{(H_{U_X}^\perp, U_\emptyset)}=J_{\{w\}}.$$
\end{example}


\section{Condition (L)}

Let $(H,U)$ be an ideal pair for $E$. Recall that each $\mu\in \supp U^\perp$ is a cycle without an entrance in $E$ (Remark \ref{rem3.2}(4)). In particular, if $E$ satisfies Condition (L), we then have $U^\perp= U_\emptyset$ and Theorem \ref{thm3.5} implies that every annihilator $\Ann (\jhu)=J_{H^\perp}$ is gauge-invariant. We prove the converse  in the following proposition, where equivalent conditions regarding annihilators and regular ideals of $C^*(E)$ are provided for the Condition (L).

\begin{prop}
Let $E$ be a graph. Then the following are equivalent:

\begin{enumerate}\label{prop4.1}
  \item $E$ satisfies Condition (L);
  \item the annihilator $\Ann(I)$ is gauge-invariant for every ideal $I$ of $C^*(E)$;
  \item regular ideals of $C^*(E)$ are all gauge-invariant.
\end{enumerate}
\end{prop}

\begin{proof}
(1) $\Longrightarrow$ (2). Suppose that $E$ satisfies Condition (L). For each ideal $I=\jhu$ of $C^*(E)$, Theorem \ref{thm3.5} implies $\mathrm{Ann}(I)=J_{(\hup,U^\perp)}$. Moreover, we have $\chp \cap \ch=\emptyset$ by Condition (L) (cf. Remark \ref{rem3.2}(4)) and hence $U^\perp=U_\emptyset$. Therefore, $\mathrm{Ann}(I)=J_{(\hup,U_\emptyset)}=J_{\hup}$ is a gauge-invariant ideal.

(2) $\Longrightarrow$ (3) is immediate because every regular ideal $I$ satisfies $I=\Ann(\Ann(I))$.

(2) and (3) $\Longrightarrow$ (1). We prove the contrapositive statements: assuming $E$ does not satisfy Condition (L), we construct a regular ideal $I$ in $C^*(E)$ such that both $I$ and $\Ann(I)$ are not gauge-invariant.

So, let $\mu$ be a cycle in $E$ without an entrance. Put
\begin{equation}\label{eq3.6}
H:=\{v\in E^0: \mu^0 \nleq v\}
\end{equation}
which is a saturated and hereditary subset of $E^0$. Then $\mu^0 \leq v$\footnote{This means that there exists $\alpha\in E^*$ such that $s(\alpha)=v$ and $r(\alpha)=s(\mu)$.} for all $v\in E^0\setminus H$ and $\ch$ is the set of permutations of $\mu$. Fix an open set $\emptyset \subsetneq X \subsetneq\T$ such that $\inte(\cl(X))=X$ (for instance, take $X=\{\exp(it): 0<t<\pi\}$). If we define $U:\ch \rightarrow \op$ by $U(\nu)=X$ for every $\nu\in \ch$, then $(H,U)$ is an ideal pair for $E$, and $I=\jhu$ is our desired ideal. Indeed, since $\overline{H \cup \mu^0}=E^0$, we have $\hup=\emptyset$ and
$$U^\perp(\nu)=\left\{
                 \begin{array}{ll}
                   \T\setminus \cl(X) & \text{ for } \nu\in \ch \\
                   \emptyset & \text{ for } \nu \in \chp\setminus \ch.
                 \end{array}
               \right.
$$
We should notice that we have $\ch\subseteq \chp$ here, and hence $\chp \cap \ch =\ch$. Similarly, one gets $(\hup)_{U^\perp}^\perp= E^0 \setminus \overline{\mu^0}=H$ and moreover,
$$U^{\perp\perp}(\nu)=\T\setminus \cl(U^\perp(\nu))=\T \setminus \cl(\T\setminus \cl(X))= \inte(\cl(X))=X= U(\nu)$$
for every $\nu\in \ch= \mathfrak{C}((\hup)_{U^\perp}^\perp)$. It follows that $(H,U)^{\perp\perp}=(H,U)$ and thus
$$\Ann(\Ann(\jhu))=J_{(H,U)^{\perp\perp}}=\jhu.$$
Consequently, $\jhu$ is a non-gauge-invariant regular ideal of $C^*(E)$ and the proof is completed.
\end{proof}

It follows from the above proof that if $E$ satisfies Condition (L), then $\Ann(\jhu)=J_{\hup}$ for every ideal $\jhu$ of $C^*(E)$. For instance, both graphs of Examples \ref{ex3.7} and \ref{ex3.8} satisfy Condition (L) and we saw in the above proposition that annihilators in such graph $C^*$-algebras are gauge-invariant.

\begin{rem}
One may compare the results of Sections 3 and 4 with the annihilator characterizations of \cite{gon22,vas23,vas24} for Leavitt path algebras. Recall that a Leavitt path algebra $L_K(E)$, over a coefficient field $K$, is equipped with a $\mathbb{Z}$-grading which is induced from the length of paths in the underlying graph $E$, and $\mathbb{Z}$-graded ideals of $L_K(E)$ are one-to-one corresponding with the gauge-invariant ideals of the graph $C^*$-algebra $C^*(E)$. (\cite{abr17} is an excellent book to study this class of algebras.) So, sometimes in the literature, the $\mathbb{Z}$-grading on the Leavitt path algebras is compared with the gauge action on the graph $C^*$-algebras. It is worth noting the following remarks:
\begin{enumerate}
  \item It is shown in \cite[Theorem 3.3]{gon22} that every annihilator $\Ann_{L_K(E)}(I)$ of an ideal $I\lhd L_K(E)$ is a $\mathbb{Z}$-graded ideal. But, in the graph $C^*$-algebra setting, Theorem \ref{thm3.5} says that $\Ann_{C^*(E)}(I)$ for an ideal $I\lhd C^*(E)$ is not necessarily gauge-invariant. For instance, if $E$ contains a cycle with no entrances, then by the proof $(2),(3) \Rightarrow (1)$ of Proposition \ref{prop4.1}, there is an ideal $I$ of $C^*(E)$ such that $\Ann_{C^*(E)}(I)$ is non-gauge-invariant.
  \item Analogously, every regular ideal in $L_K(E)$ is a $\mathbb{Z}$-graded ideal \cite[Corollary 3.4]{gon22}, while we saw in Proposition \ref{prop4.1} that regular ideals of $C^*(E)$ are all gauge-invariant if, and only if, the graph $E$ satisfies Condition (L).
  \item Theorem \ref{thm3.5} parallels a result of Lia Va$\breve{\text{s}}$ for the characterization of annihilators in the Leavitt path algebras \cite[Theorem 3.2]{vas24}. Recall that every ideal $I$ in a Leavitt path algebra $L_K(E)$ is generated by a saturated hereditary set $H$ and a map $P:\ch \rightarrow K[x]$ into the set of $x$-variable polynomials with coefficients from $K$ (cf. \cite[Proposition 2.8.5]{abr17}).\footnote{In the case that $E$ is a non-row-finite graph, $H$ must replaced by an admissible pair $(H,S)$.} In this case, we write $I=I_{(H,P)}$. It is proven in \cite[Theorem 3.2]{vas24} that
        $$ \Ann_{L_K(E)}(I_{(H,P)})= I_{H_P^\perp},$$
where $I_{H_P^\perp}$ is the ($\mathbb{Z}$-graded) ideal of $L_K(E)$ generated by $H_P^\perp:=E^0\setminus \overline{H \cup \supp P}$.
\end{enumerate}
\end{rem}


\section{Regular Ideals}

In this section, we provide a description for regular ideals of $C^*(E)$. By Theorem \ref{thm3.5}, an ideal $\jhu$ is regular if and only if
$$\jhu= \Ann (\Ann (\jhu))= J_{(H,U)^{\perp \perp}}.$$
Thus, characterizing regular ideals reduces to finding necessary and sufficient conditions on an ideal pair $(H,U)$ for which $(H,U)^{\perp\perp}=(H,U)$. We establish such conditions in the following theorem:

\begin{thm}\label{thm4.1}
Let $(H,U)$ be an ideal pair for $E$. Then the following statements are equivalent:
\begin{enumerate}
  \item $(H,U)=(H,U)^{\perp \perp}$.
  \item \begin{itemize}\vspace{2mm}
          \item[(a)] $\overline{\Sigma (H,U)} \setminus \Sigma(H,U)=\overline{\Sigma (H_{U}^\perp,U^\perp)} \setminus \Sigma(H_U^\perp,U^\perp)$,
          \item[(b)] $\supp U=\supp U^\perp$, and
          \item[(c)] $\inte (\cl(U(\mu)))= U(\mu)$ for all $\mu\in \ch$.
        \end{itemize}
  \item \begin{itemize}\vspace{2mm}
          \item[(a)] $\overline{H}\setminus \Sigma(H,U) \subseteq \overline{\Sigma(H_U^\perp,U^\perp)}$,
          \item[(b)] each cycle in $\ch$ has no entrances in $E$, and
          \item[(c)] $\inte (\cl(U(\mu)))= U(\mu)$ for all $\mu\in \ch$.
        \end{itemize}
\end{enumerate}
\end{thm}

\begin{proof}
(1) $\Longrightarrow$ (2). By definition, statement (1) means $H=(\hup)_{U^\perp}^\perp$ and $U=U^{\perp\perp}$. Then, (2)(b) follows directly from the fact
$$\supp U^{\perp\perp} \subseteq \supp U^\perp \subseteq \supp U$$
combining with $U^{\perp\perp}=U$. Moreover, for every $\mu\in \supp U$, we may write
$$U(\mu)=U^{\perp\perp}(\mu)= \T \setminus \cl(U^\perp(\mu)) =\T \setminus \cl (\T\setminus \cl(U(\mu)))= \inte (\cl(U(\mu))),$$
so (2)(c) holds.

To prove (2)(a), fix $v\in \overline{\Sigma (H,U)} \setminus \Sigma(H,U)$. First, $v\notin H=(\hup)_{U^\perp}^\perp$ yields $v\in \overline{\Sigma (H_{U}^\perp,U^\perp)}$. Moreover, one may write
\begin{align} \label{eq4.1}
\Sigma(H_U^\perp,U^\perp)&= H_U^\perp \cup \left( \bigcup \{\mu^0: \mu\in \supp U^\perp\} \right) \\
&= H_U^\perp \cup \left( \bigcup \{\mu^0: \mu \in \supp U\} \right) \nonumber \\
&= \hup \cup \left( \Sigma(H,U) \setminus H \right)\nonumber.
\end{align}
But, $v\in \overline{\Sigma(H,U)}=E^0\setminus \hup$ gives $v\notin \hup$, and together with the assumption $v\notin \Sigma(H,U)$, (\ref{eq4.1}) implies $v\notin \Sigma(\hup,U^\perp)$. Consequently,
$$\overline{\Sigma (H,U)} \setminus \Sigma(H,U) \subseteq \overline{\Sigma (H_{U}^\perp,U^\perp)} \setminus \Sigma(H_U^\perp,U^\perp).$$
The reverse inclusion may also be proven by dualizing the above argument and applying $(H,U)^{\perp \perp}=(H,U)$.

(2) $\Longrightarrow$ (3). Assume the conditions stated in (2) hold. (3)(a) follows from (2)(a) because
\begin{align*}
\overline{H}\setminus \Sigma(H,U) &\subseteq \overline{\Sigma(H,U)} \setminus \Sigma(H,U)\\
 &= \overline{\Sigma (H_{U}^\perp,U^\perp)} \setminus \Sigma(H_U^\perp,U^\perp)\\
 &\subseteq \overline{\Sigma (H_{U}^\perp,U^\perp)}.
\end{align*}

For (3)(b), let $\mu\in \ch$ be given. If $\mu$ has an entrance in $E$, then such entrances necessarily come from $H$ and since $H\cap\hup =\emptyset$, we have $\mu\notin \chp \supseteq \supp U^\perp=\supp U$. It follows
$$\mu^0 \subseteq \overline{\Sigma (H,U)} \setminus \Sigma(H,U) \stackrel{\text{by (2)(a)}}{=} \overline{\Sigma (H_{U}^\perp,U^\perp)} \setminus \Sigma(H_U^\perp,U^\perp),$$
which is a contradiction because all entrances of $\mu$ come from $H$ and $H \cap \Sigma(\hup,U^\perp)=\emptyset$. Therefore, $\mu$ has no entrances in $E$.

(3) $\Longrightarrow$ (1). Applying Theorem \ref{thm3.5} on the inclusion $\jhu \subseteq \Ann(\Ann(\jhu))$ implies $\jhu \subseteq J_{(H,U)^{\perp \perp}}$. In particular, $H\subseteq (\hup)_{U^\perp}^\perp$.

We claim that
\begin{equation}\label{eq4.2}
\supp U=\supp U^\perp =\supp U^{\perp\perp}
\end{equation}
and $U^{\perp\perp}=U$. To see (\ref{eq4.2}) above, take $\mu\in \supp U$. Then $\cl(U(\mu))\neq \emptyset, \T$ by (3)(c), $\mu\in \chp$ by (3)(b), and since $U^\perp(\mu)=\T \setminus \cl(U(\mu))\neq \emptyset$, we get $\mu\in \supp U^\perp$. Therefore $\supp U\subseteq \supp U^\perp$, and since the reverse inclusion is trivial, we deduce that  $\supp U= \supp U^\perp$. The proof of $\supp U^\perp = \supp U^{\perp\perp}$ is analogous. Moreover, for each $\mu\in \supp U^{\perp\perp}$, one may write
\begin{align*}
U^{\perp\perp}(\mu)=\T \setminus \cl(U^\perp(\mu))=\T\setminus \cl(\T \setminus & \cl(U(\mu)))\\
&=\inte(\cl(U(\mu))\stackrel{\text{by (3)(c)}}{=}U(\mu),
\end{align*}
whence $U^{\perp\perp}=U$ as claimed.

To complete the proof, it remains to verify that $(\hup)_{U^\perp}^\perp \subseteq H$. So, fix an arbitrary $v\in (\hup)_{U^\perp}^\perp=E^0\setminus \overline{\Sigma(\hup,U^\perp)}$. Note that $v\notin \overline{H}\setminus \Sigma(H,U)$ by (3)(a). If $v\notin H$ on the contrary, then the the following cases may occur:
\begin{itemize}
  \item[Case I:] $v \leq \mu^0$ for some $\mu\in \supp U$, or
  \item[Case II:] $v\leq \hup$.
\end{itemize}
In each one of the above cases, we get
\begin{align*}
v &\leq \hup \cup \left( \bigcup \{\mu^0:\mu\in \supp U\}\right)\\
&= \hup \cup \left( \bigcup \{\mu^0:\mu\in \supp U^\perp\}\right) \hspace{10mm} (\text{as } \supp U=\supp U^\perp)\\
&=\Sigma(\hup,U^\perp),
\end{align*}
and thus $v\in \overline{\Sigma(\hup,U^\perp)}$. This contradicts $v\in (\hup)_{U^\perp}^\perp=E^0 \setminus \overline{\Sigma(\hup, \upe)}$, so we must have $v\in H$. Therefore, $(\hup)_{U^\perp}^\perp \subseteq H$ and the proof is completed.
\end{proof}

As noted above, the gauge-invariant ideals of $C^*(E)$ are corresponding to the ideal pairs of the form $(H,U_\emptyset)$. In this case, we have $H_{U_\emptyset}^\perp =E^0\setminus \overline{H}$ and  $U_\emptyset^\perp = U_\emptyset$, so $(H,U_\emptyset)^\perp=(H_{U_\emptyset}^\perp,U_\emptyset)$. If we write $H^\perp_{U_\emptyset}$ by $H^\perp$ and $J_{(H,U_\emptyset)}$ by $J_H$ to simplify the notations (it coincides with the definition of $J_H$ in (\ref{eq2.1})), applying Theorem \ref{thm4.1} to the case $U=U_\emptyset$ yields:

\begin{cor}[{See \cite[Proposition 3.4]{bro22}}]\label{cor5.2}
Let $J_H$ be a gauge-invariant ideal of $C^*(E)$. Then the following are equivalent:
\begin{enumerate}
  \item $J_H$ is a regular ideal;
  \item $H=H^{\perp\perp}$;
  \item $\overline{H}\setminus H=\overline{H^\perp}\setminus H^\perp$;
  \item $\overline{H}\setminus H\subseteq \overline{H^\perp}$.
\end{enumerate}
\end{cor}

For example, let $E$ be the graph

\begin{center}
\begin{tikzpicture}
\node (w) at (2,-.5) {$w$};
\node (x3) at (0,.8) {$x_3$};
\node (v) at (-2,-.5) {$v$};
\node (x2) at (0,-.5) {$x_2$};
\node (x1) at (0,-1.8) {$x_1$};

\draw[->] (x3) ..controls (-1,1.9) and (1,1.9) .. node[left=0pt] {$$} (x3);
\draw[->] (x1) ..controls (-1,-2.9) and (1,-2.9) .. node[left=10pt] {$\mu$} (x1);

\path[<-] (x3) edge node[above=-14pt] {} (w);
\path[<-] (x2) edge node[above=-14pt] {} (w);
\path[->] (x1) edge node[above=-14pt] {} (x2);
\path[->] (x3) edge node[above=-14pt] {} (x2);
\path[<-] (x2) edge node[above=-14pt] {} (v);

\draw[dashed,color=red] (-2,-.5) ellipse (5mm and 5mm) node[left=15pt] {$H$};

\end{tikzpicture}
\end{center}
and consider the ideal pairs $(H,U)$ with $H=\{v\}$ and functions $U:\ch \rightarrow \op$. Note that  $\ch=\{\mu\}$. In the case that $U(\mu)\neq \emptyset$ we have
$$\begin{array}{ll}
  \hspace{1cm} \overline{H}=\{v,x_2\},  & \hup=E^0\setminus \overline{\Sigma(H,U)}=\{w,x_3\}, \\
  \Sigma(H,U)=\{v,x_1\}, & \chp=\{\mu\}, \\
  \overline{\Sigma(H,U)}=\{v,x_1,x_2\}, \hspace{1cm} & \Sigma(\hup,U^\perp)=\{w,x_1,x_3\}, \\
    & \overline{\Sigma(\hup,U^\perp)}=\{w,x_1,x_2,x_3\}.
\end{array}
$$
Since $\overline{H}\setminus \Sigma(H,U) \subseteq \overline{\Sigma(\hup,U^\perp)}$ and $\mu$ has no entrances in $E$, Theorem \ref{thm4.1} implies that $\jhu$ is a regular ideal of $C^*(E)$ if and only if $\inte(\cl (U(\mu)))=U(\mu)$.

Furthermore, if $U(\mu)=\emptyset$, then $H^\perp=E^0\setminus \overline{H}=\{w,x_1,x_3\}$ and $\overline{H^\perp}=\{w,x_1,x_2,x_3\}$. Therefore, $\overline{H} \setminus H=\{x_2\}\subseteq \overline{H^\perp}$ and we conclude by Corollary \ref{cor5.2} that $J_H$ is a regular ideal in $C^*(E)$.


\section{Primitive ideals}

The final section is devoted to computing the annihilators of primitive ideals in a graph $C^*$-algebra $C^*(E)$. As this computation was done for all gauge-invariant ideals\footnote{If $J_H$ is a gauge-invariant ideal, then $\mathrm{Ann}(J_H)=J_{H^\perp}$ where $H^\perp:=E^0 \setminus \overline{H}$.},
we only consider non-gauge-invariant primitive ideals and show that their annihilator are zero. So, this is an immediate consequence (which is interesting in its own right): every regular primitive ideal of $C^*(E)$ is gauge-invariant.

Let us first recall the structure of primitive ideals in a graph $C^*$-algebra $C^*(E)$.

\begin{defn}
A \emph{maximal tail} in $E$ is a non-empty subset $M \subseteq E^0$ satisfying the following conditions:
\begin{enumerate}[(MT1)]
  \item For every $v\in E^0$ and $w\in M$ with $v \leq w$ we then have $v\in M$.
  \item For every $v\in M$, there exists $e\in E^1$ such that $r(e)=v$ and $s(e)\in M$.
  \item (Downward directed property). For each $v,w\in M$, there exists $y\in M$ such that $y \leq v,w$.
\end{enumerate}
\end{defn}

Let $M$ be a maximal tail in $E$ and write its complement by $H:=E^0\setminus M$. By (MT1) and (MT2), $H$ is a hereditary and saturated subset of $E^0$ and we may construct the quotient graph $E\setminus H$ with the vertex set $(E\setminus H)^0=M$. We say that $M$ is an \emph{aperiodic} maximal tail if $E\setminus H$ satisfies Condition (L), and a \emph{periodic} maximal tail otherwise. So, if $M$ is a periodic maximal tail, then the quotient graph $E\setminus H$ contains a cycle $\mu$ without an entrance. In this case, (MT3) implies that such cycle $\mu$ is unique up to permutations. Note that $\mu$ may have some entrances from $H$ as a cycle in $E$. Following \cite{hon04}, we write by $\mathcal{M}_\gamma(E)$ the set of aperiodic maximal tails, and by $\mathcal{M}_\tau(E)$ the set of periodic maximal tails in $E$.

The structure of the primitive ideal space of a graph $C^*$-algebra $C^*(E)$ is well-known by \cite{bat02, hon04}. Briefly, we have a full description of primitive ideals by the one-to-one correspondence
$$M\in \mathcal{M}_\gamma(E) \longmapsto J_{E^0\setminus M}$$
for the gauge-invariant primitive ideals \cite[Theorem 4.7]{bat02} together with the bijection
$$(M,z)\in \mathcal{M}_\tau(E) \times \T \longmapsto I_{M,z}$$
onto the non-gauge-invariant primitive ideals $I_{M,z}$ of $C^*(E)$ \cite[Theorem 2.10]{hon04}. Here, $I_{M,z}$ is the ideal of $C^*(E)$ generated by $\{p_v: v\in E^0\setminus M\}\cup \{zp_{r(\mu)}-s_{\mu}\}$, where $\mu$ is a cycle with no entrances in the subgraph $E\setminus (E^0\setminus M)$.

To prove Theorem \ref{thm5.2} below, we need to construct an ideal pair $(H,U)$ for a primitive ideal $I_{M,z}$ of $C^*(E)$ such that $I_{M,z}=J_{(H,U)}$.

\begin{lem}\label{lem5.1}
Let $I_{M,z}$ be a (non-gauge-invariant) primitive ideal of $C^*(E)$ for some $(M,z)\in \mathcal{M}_\tau(E) \times \mathbb{T}$. If we define $H:=E^0\setminus M$ and the map $U:\ch \rightarrow \op$ by $U(\mu)=\mathbb{T}\setminus \{z\}$ for $\mu\in \ch$, then $(H,U)$ is an ideal pair in $E$ such that $I_{M,z}=J_{(H,U)}$.
\end{lem}

\begin{proof}
We know that $H=H_{I_{M,z}}$ by \cite[Lemma 2.6(1)]{hon04}. Since $M$ is a periodic maximal tail, there is a cycle $\mu$ with no entrances in the quotient graph $E\setminus H=E^*M$. By the (MT3) property, we have $v \leq \mu^0$ for every $v\in M=E^0\setminus H$, so $\ch$ precisely is the set of permutations of $\mu$. It follows that $(H,U)$ is an ideal pair for $E$.

In order to prove $I_{M,z}=\jhu$, we show that the generating sets of $I_{M,z}$ and $\jhu$ produce same ideals in $C^*(E)$. Since $H_{I_{M,z}}=H_{\jhu}=H$, it suffices to show that the ideal generated by $zp_{r(\mu)}-s_\mu$  coincide with the one by $\tau_\mu^U$. Let $\pi:p_{r(\mu)} C^*(E) p_{r(\mu)} \rightarrow C(\T)$ be the isomorphism of (\ref{eq2.2}). Since $U(\mu)=\T\setminus \{z\}$, we have $h_{U(\mu)}(t)=|t-z|$ and the ideal of $C(\mathbb{T})$ generated by $h_{U(\mu)}(t)$ is equal to
$$\{f\in C(\mathbb{T}): f(z)=0\}=\langle q_z(t) \rangle_{C(\mathbb{T})},$$
where $q_z(t)=z-t$ (i.e. $\langle h_{U(\mu)}(t) \rangle_{C(\T)} =\langle q_z(t)\rangle_{C(\T)}$). So, elements $\pi^{-1}(h_{U(\mu)}(t))$ and $\pi^{-1}(q_z(t))$ give rise to same ideals in $p_{r(\mu)}C^*(E) p_{r(\mu)}$, and hence in $C^*(E)$. Since
$$\pi^{-1}(h_{U(\mu)}(t))=\tau_\mu^U \text{ and } \pi^{-1}(q_z(t))=zp_{r(\mu)}-s_\mu,$$
we conclude the result.
\end{proof}

\begin{thm}\label{thm5.2}
If $I_{M,z}$ is a non-gauge-invariant primitive ideal of $C^*(E)$ for some $(M,z)\in \mathcal{M}_\tau(E) \times \mathbb{T}$, then
$$\mathrm{Ann}(I_{M,z})=(0).$$
\end{thm}

\begin{proof}
By Lemma \ref{lem5.1}, there is an ideal pair $(H,U)$ such that $I_{M,z}=\jhu$. Then, Theorem \ref{thm3.5} yields
$$\Ann(I_{M,z})=\Ann(\jhu)= J_{(\hup,U^\perp)}.$$
If $\mu$ is a cycle without an entrance in the subgraph $E^* M=E\setminus H$, then the (MT3) property of $M$ implies $v\leq \mu^0$ for all $v\in M= E^0\setminus H$. Hence, $\hup=E^0\setminus \overline{H \cup \mu^0}=\emptyset$.

Furthermore, we have $U(\nu)=\T\setminus \{z\}$ and thus
$$U^\perp(\nu)\stackrel{\text{Def. }\ref{defn3.1}}{=}\T \setminus \cl(\T \setminus \{z\})=\T \setminus \T=\emptyset$$
for every $\nu\in \chp \cap \ch$. Therefore, $(\hup,U^\perp)=(\emptyset, U_\emptyset)$, and hence $\Ann(I_{M,z})=J_{(\emptyset, U_\emptyset)}=(0)$ as desired.
\end{proof}

In particular, if $I_{M,z}$ is a non-gauge-invariant primitive ideal, then Theorem \ref{thm5.2} says that
$$\Ann(\Ann(I_{M,z}))=C^*(E)\neq I_{M,z},$$
and $I_{M,z}$ is not a regular ideal. Consequently,

\begin{cor}\label{cor5.4}
Regular primitive ideals of $C^*(E)$ are all gauge-invariant.
\end{cor}


\section*{Declarations}

\subsection*{Conflict of interest} The author declares that he has no conflict of interest.

\subsection*{Data availability}
There is no data used in throughout this article.

\subsection*{Funding}
This research was partially supported by Shahid Chamran University of Ahvaz (grant no. SCU.MM1404.279).


\end{document}